\documentclass[11pt,a4paper]{amsart}
\usepackage{newtxtext,newtxmath} 
\usepackage[dvipsnames]{xcolor} 
\usepackage{hyperref,cite} 
\usepackage{pgf,tikz-cd} 
\usepackage{caption}
\newtheorem{theorem}[equation]{Theorem}

\newtheorem*{theoremA}{Theorem A}
\newtheorem*{theoremB}{Theorem B}
\newtheorem*{theoremC}{Theorem C}
\newtheorem*{theorem*}{Theorem}
\newtheorem{lemma}[equation]{Lemma}
\newtheorem{proposition}[equation]{Proposition}
\newtheorem{corollary}[equation]{Corollary}
\newtheorem*{corollary*}{Corollary}

\newtheorem{question}[equation]{Question}

\theoremstyle{definition}

\newtheorem{example}[equation]{Example}
\newtheorem{definition}[equation]{Definition}

\newtheorem{remark}[equation]{Remark}

\newcommand{\supp}{\operatorname{Supp}}

\newcommand{\ample}{\operatorname{Amp}}
\newcommand{\mori}{\overline{\mathbb{NE}}}
\newcommand{\cyl}{\operatorname{cyl}}

\hypersetup{
    colorlinks   = true,    
    urlcolor     = Mahogany,    
    linkcolor    = Mahogany,    
    citecolor    = Mahogany,    
    pdftitle={Polar Cylinders of Conic Bundle Type on Smooth Del Pezzo Surfaces of Degree Two},
    pdfauthor={Sungwook Jang, Jaehyun Kim, and Alexander Perepechko},
    pdfkeywords={Ga-action, del Pezzo surface, ample polar cylinder, conic bundle type},
}

\makeatletter\@addtoreset{equation}{section} \makeatother 

\makeatletter 
\def\@seccntformat#1{\@ifundefined{#1@cntformat}%
    {\csname the#1\endcsname\quad} 
    {\csname #1@cntformat\endcsname}} 
\newcommand{\section@cntformat}{\thesection.~~~}
\makeatother

\title{Polar Cylinders of Conic Bundle Type on\\ Smooth Del Pezzo Surfaces of Degree Two}

\author{Sungwook Jang}
\author{Jaehyun Kim}
\author{Alexander Perepechko}

\makeatletter
\renewcommand{\@setauthors}{%
  \par\addvspace{0.55\baselineskip}%
  {\centering\normalsize\fontfamily{cmss}\fontseries{bx}\selectfont
   \def\and{\enspace$\cdot$\enspace}%
   \authors\par}%
}
\makeatother

\thanks{%
  \noindent\begin{minipage}[t]{\dimexpr\linewidth-\parindent\relax}
  \raggedright
  \hypersetup{urlcolor=black}%
  Sungwook Jang\\
  \href{mailto:swjang@ibs.re.kr}{\textit{swjang@ibs.re.kr}}\quad\href{https://orcid.org/0000-0003-4502-2708}{ORCID~0000-0003-4502-2708}\\
  Center for Complex Geometry, Institute for Basic Science, Daejeon 34126, Republic of Korea\\[4pt]
  \makebox[0pt][r]{$\boxtimes$\enspace}Jaehyun Kim\\
  \href{mailto:kjh6691@kangwon.ac.kr}{\textit{kjh6691@kangwon.ac.kr}}\quad\href{https://orcid.org/0009-0005-1425-9974}{ORCID~0009-0005-1425-9974}\\
  Research Institute for Mathematical Sciences, Kangwon National University\\
  College of Natural Sciences Building 5, 1 Kangwondaehak-gil, Chuncheon-si 24341, Republic of Korea\\[4pt]
  Alexander Perepechko\\
  \href{mailto:a@perep.ru}{\textit{a@perep.ru}}\quad\href{https://orcid.org/0000-0002-1584-6127}{ORCID~0000-0002-1584-6127}\\
  Faculty of Computer Science, HSE University, Moscow 109028, Russia
  \end{minipage}\nopunct
}


\begin{document}
\begin{abstract}
We study polar cylinders for polarizations of conic bundle type and length zero on smooth del Pezzo surfaces of degree two. By resolving the base points of the pencils induced by cylinder projections, we compare the resulting fibrations with the fixed conic bundle. We show that the conic bundle pencil is the only base-point-free pencil that can arise. It occurs precisely when the coefficient of the fiber class in the normalized polarization exceeds three, and for each such polarization we construct a polar cylinder isomorphic to the affine plane. When the fiber coefficient exceeds one, our constructions from tacnodal or oscnodal pairs of sections yield pencils with ample general members as well as pencils with non-ample general members. When the coefficient is positive and at most one, we prove that a polar cylinder whose pencil has a non-ample general member exists if and only if the conic bundle admits a tacnodal pair. We establish the same criterion for cylinders whose pencils have an ample general member of fiber degree at most six.
\end{abstract}
\maketitle

\section{Introduction}\label{sec:intro}
Throughout this paper, all varieties are defined over an algebraically closed field of characteristic zero. A \emph{cylinder} in a normal projective variety $X$ is a Zariski open subset isomorphic to $\mathbb{A}^{1}\times Z$ for some affine variety $Z$. The existence of a cylinder is of interest in its own right. For instance, if $X$ admits a cylinder, then $X$ is uniruled. Indeed, the closures of the $\mathbb{A}^{1}$-fibers of the cylinder form a covering family of rational curves on $X$. Moreover, if $X$ is smooth, then a general member of this family gives rise to a free rational curve on $X$.

Let $H$ be an ample divisor on $X$. A cylinder is said to be \emph{$H$-polar} if its complement is the support of an effective $\mathbb{R}$-divisor that is numerically equivalent to $H$. Beyond the geometric aspects discussed above, the existence of polar cylinders is closely related to additive group actions on affine cones, as established in \cite{Kishimoto2013}, and to the flexibility of affine cones \cite{Arzhantsev2013,Kim2021}; see \cite{Cheltsov2021} for a survey. In this context, polar cylindricity of del Pezzo surfaces has been studied extensively. The existence of anticanonical polar cylinders on smooth del Pezzo surfaces was determined in \cite{Kishimoto2009,Kishimoto2014,Cheltsov2016}, and the problem was subsequently extended in \cite{Cheltsov2017} to almost ample divisors. Every ample class on a smooth del Pezzo surface of degree at least four admits a polar cylinder, whereas in degree three the only exceptions are positive multiples of the anticanonical class (see Theorem \ref{thm:prior}).

Although many cases have been settled, the ample polar cylindricity remains incomplete for smooth del Pezzo surfaces of low degrees. In lower degrees, the answer depends on the numerical type of the polarization. Using a classification of ample divisors in \cite{Fujita1987,Cheltsov2017}, every ample divisor is of either birational type or conic bundle type, and each numerical class is further divided into finitely many types according to the associated extremal rays of the Mori cone (see Section \ref{sec:pre}). In degree two,  Cheltsov et al. \cite{Cheltsov2017} proved that if $H$ is of birational type of rank $\ge 3$ or of conic bundle type of length $\ge 3$, then there exists an $H$-polar cylinder. They also showed that if $H$ is of birational type of rank $\le 1$, then no $H$-polar cylinder exists. Later, the second author and Won \cite{KW2025} studied the case where $H$ is of birational type of rank 2. This leaves three cases of conic bundle type open, leading naturally to the following question.

\begin{samepage}
\begin{question}\label{intro:degree-two-question}
Let $S$ be a smooth del Pezzo surface of degree two and $H$ an ample divisor on $S$. Suppose that
$$ \mu H\equiv -K_S+aB+a_1E_1+a_2E_2, $$
where $\mu,a>0$, $a_1,a_2\geq0$, $B$ is a $(0)$-curve, and $E_1,E_2$ are disjoint $(-1)$-curves with $B\cdot E_i=0$ for $i=1,2$. For which such $H$ does $S$ contain an $H$-polar cylinder?
\end{question}
\end{samepage}

The following result of \cite{Cheltsov2017} gives a sufficient numerical condition for the existence of a polar cylinder.

\begin{proposition}[\hspace{1sp}{\cite[Theorem~6.2.11]{Cheltsov2017}}]\label{thm:partial}
Let $S$, $H$, and $a$ be as in Question~\ref{intro:degree-two-question}. If $a>\frac{10}{3}$, then $S$ contains an $H$-polar cylinder.
\end{proposition}

The present paper focuses on the length-zero case of Question \ref{intro:degree-two-question}, that is $a_{1}=a_{2}=0$. Since the existence of an $H$-polar cylinder is preserved under positive rescaling of $H$, it suffices to consider the classes $H_a=-K_S+aB$ for $a>0$, where $B$ is a general fiber of a fixed conic bundle $\beta:S\to\mathbb P^1$. Our approach is based on the pencil of rational curves associated with a cylinder structure. Taking the closures of its affine-line fibers in $S$ and resolving the base locus yields a $\mathbb P^1$-fibration on a smooth surface. A general member $F$ of the pencil may be singular at a base point, although its intersection with the cylinder is smooth. The resulting fibration allows the boundary to be studied in relation to the positivity of $F$ and its adjoint $K_S+F$.
\medskip

To formulate our main results, we fix some notation. Let $S$ be a smooth del Pezzo surface of degree two, $\beta:S\to \mathbb{P}^{1}$ a fixed conic bundle with a general fiber $B$, and $H_{a}=-K_{S}+aB$ an ample divisor.

We first prove that in the length zero case, $a>3$ is enough for the existence of an $H_{a}$-polar cylinder. In fact, this condition is necessary and sufficient for the existence of an $H_{a}$-polar cylinder with a base-point-free pencil.

\begin{theoremA}[Theorem \ref{bf:characterization}]
The surface $S$ contains an $H_a$-polar cylinder with a base-point-free pencil if and only if ~$a>3$. Every such pencil equals $|B|$, independently of $a$ and of the choice of cylinder. For every $a>3$, there is an $H_a$-polar cylinder isomorphic to $\mathbb A^2$ with this pencil.
\end{theoremA}

In general, a pencil associated with an $H_{a}$-polar cylinder may have a base point. In this case, the existence of an $H_{a}$-polar cylinder can be understood in terms of a pair of sections of $\beta$. 

For the following theorem, we recall some terminology. A \emph{tacnodal pair} consists of two $(-1)$-sections meeting at a single point with intersection multiplicity two. An \emph{oscnodal pair} consists of a $(-1)$-section and a section of self-intersection $1$ meeting at a single point with intersection multiplicity three. See Definitions \ref{pre:tacnodal} and \ref{pre:oscnodal}. We also say that a pencil is \emph{ample} if its members are ample.

\begin{theoremB}[Theorem \ref{na:characterization}]
The following conditions are equivalent:
\begin{enumerate}
 \item $S$ contains an $H_a$-polar cylinder with a non-ample pencil;
 \item $S$ contains an $H_a$-polar cylinder whose general pencil member $F$ has a non-big adjoint $K_S+F$;
 \item Either $a>1$ or $\beta$ admits a tacnodal pair.
\end{enumerate}
\end{theoremB}

In the above theorem, we only consider an $H_{a}$-polar cylinder with a non-ample pencil. This naturally leads to the question of the existence of an $H_{a}$-polar cylinder with an ample pencil. Let $D$ be an effective $\mathbb{R}$-divisor defining an $H_{a}$-polar cylinder. If the pencil associated with the cylinder is ample, then every irreducible component of $D$ passes through the unique base point of the pencil. Thus, the ampleness of the pencil imposes stronger restrictions on the boundary configuration of the cylinder.
\medskip

For an $H_{a}$-polar cylinder with an ample pencil, we have the following criteria.

\begin{theoremC}[Corollary \ref{thm:ample big a} and Proposition \ref{ap:low-degree}]
The following statements hold:
\begin{enumerate}
 \item If $a>1$, then $S$ contains an $H_a$-polar cylinder with an ample pencil if and only if $\beta$ admits a tacnodal or oscnodal pair.
 \item If $0<a\leq1$, then $S$ contains an $H_a$-polar cylinder with an ample pencil satisfying $B\cdot F\leq6$ if and only if $\beta$ admits a tacnodal pair.
\end{enumerate}
\end{theoremC}

This paper is organized as follows: Section~\ref{sec:pre} recalls the preliminaries, and Section~\ref{sec:bpf} provides the sharp bound $a>3$ for the existence of ~$H_a$-polar cylinders with base-point-free pencils. Section~\ref{sec:nonample} establishes a criterion for the existence of ~$H_a$-polar cylinders with non-ample pencils. Section~\ref{sec:ample} treats pencils with an ample general member.

\section{Preliminaries}\label{sec:pre}
This section recalls the notions and results used throughout the paper. The discussion covers the classification of ample divisor classes on smooth del Pezzo surfaces, known results on the existence of polar cylinders, and the basic properties of conic bundles and the $\mathbb P^1$-fibrations induced by cylinder structures. The curve configurations needed for the subsequent arguments are also defined.

\subsection{Fujita types and known results}\label{pre:fujita}
The terminology for ample, nef, and big divisors follows \cite{Lazarsfeld2004}. We recall the numerical classification used in \cite{Cheltsov2017}, based on the notions introduced in \cite{Fujita1987}. Let $S_d$ be a smooth del Pezzo surface of degree $d\leq 7$. Its Mori cone $\mori(S_d)$ is rational polyhedral and generated by the classes of its $(-1)$-curves. For an ample real divisor class $H$, the \emph{Fujita invariant} is
\begin{equation*}
 \mu_H=\inf\{t>0:K_{S_d}+tH\text{ is pseudo-effective}\}.
\end{equation*}
Using the intersection pairing to identify divisor and curve classes on a surface, the \emph{Fujita face} $\Delta_H$ is the smallest extremal face of $\mori(S_d)$ containing $K_{S_d}+\mu_HH$. The \emph{Fujita rank} $r_H$ is the dimension of the linear span of $\Delta_H$.

The contraction associated with $\Delta_H$ is either birational or a conic bundle over $\mathbb P^1$. In the birational case,
\begin{equation*}
 \mu_HH\equiv-K_{S_d}+\sum_{i=1}^{r_H}\lambda_iA_i,\ 0<\lambda_i<1,
\end{equation*}
where the $A_i$ are the pairwise disjoint $(-1)$-curves contracted by this morphism. The class $H$ is then of \emph{birational type $B(r_H)$}. In the conic bundle case, let $B$ be a general fiber of the conic bundle. Then
\begin{equation}\label{pre:normalization}
 \mu_HH\equiv-K_{S_d}+aB+\sum_{i=1}^{8-d}\lambda_iA_i,\ a>0,\ 0\leq\lambda_i<1,
\end{equation}
where $A_i$ is one of the components of the $i$th reducible fiber. These components are pairwise disjoint $(-1)$-curves. The \emph{length} $\ell_H$ is the number of nonzero $\lambda_i$, and $H$ is said to be of \emph{conic bundle type $C(\ell_H)$}. Write $\ample_r^B(S_d)$ and $\ample_\ell^C(S_d)$ for the sets of ample real divisor classes of types $B(r)$ and $C(\ell)$, respectively. The classification gives
\begin{equation*}
 \ample(S_d)=
 \left(\bigcup_{r=0}^{9-d}\ample_r^B(S_d)\right)
 \bigcup\left(\bigcup_{\ell=0}^{8-d}\ample_\ell^C(S_d)\right).
\end{equation*}
The \emph{cylindrical ample cone} is the subset
\begin{equation*}
 \ample^{\cyl}(S_d)=
 \{H\in\ample(S_d):S_d\text{ contains an }H\text{-polar cylinder}\}.
\end{equation*}
The following results describe the known cylindrical loci in terms of the degree, Fujita rank, and length \cite{Cheltsov2016,Cheltsov2017}.

\begin{theorem}[\hspace{1sp}\cite{Cheltsov2016,Cheltsov2017}]\label{thm:prior}
Let $S_{d}$ be a smooth del Pezzo surface of degree $d$.
\begin{enumerate}
\item[(1)] For $4 \leq d \leq 9$, ~$\ample^{\cyl}(S_{d})=\ample(S_{d})$.

\item[(2)] $\ample^{\cyl}(S_{3})=\ample(S_{3}) \smallsetminus \ample_{0}^{B}(S_{3})$.

\item[(3)] For $d=2$,
\begin{itemize}
\item[$\bullet$] $\left(\ample_{r}^{B}(S_{2})\cup \ample_{\ell}^{C}(S_{2})\right) \subset \ample^{\cyl}(S_{2})$ for each $r, ~\ell \geq 3$.

\item[$\bullet$] $\ample^{\cyl}(S_{2}) \cap \ample_{2}^{B}(S_{2}) \neq \emptyset$.

\item[$\bullet$] $\ample^{\cyl}(S_{2}) \cap \ample_{\ell}^{C}(S_{2}) \neq \emptyset$, for each $\ell = 0, 1, 2.$

\item[$\bullet$] $\ample^{\cyl}(S_{2}) \cap \ample_{r}^{B}(S_{2}) = \emptyset$, for each $r=0, 1$.

\end{itemize}

\item[(4)] $\ample^{\cyl}(S_{1}) \cap \ample_{r}^{B}(S_{1}) = \emptyset$, for each $r=0, 1, 2$.
\end{enumerate}
\end{theorem}

Question~\ref{intro:degree-two-question} concerns the three conic bundle families of lengths zero, one, and two. The present paper studies the length zero case and also gives sufficient conditions for arbitrary conic bundle length.

\subsection{Conic bundles and pairs}
We return to the degree-two surface $S$ and the fixed conic bundle $\beta:S\to \mathbb{P}^{1}$. There are six reducible fibers, so the sum in \eqref{pre:normalization} has six terms. Since positive rescaling preserves polar cylindricity, we normalize $\mu_H=1$ from now on. Thus, in the length zero case, we consider an ample divisor of the form
\begin{equation}\label{eq:Ha}
 H_a=-K_S+aB,\qquad a>0.
\end{equation}

\begin{lemma}\label{pre:conic}
Let $S$ be a smooth del Pezzo surface of degree $d\leq7$, and let $\beta:S\to\mathbb P^1$ be a conic bundle with a general fiber $B$.
\begin{enumerate}
 \item $B^2=0$ and $-K_S\cdot B=2$.
 \item There are exactly $r=8-d$ reducible fibers. Each is of the form $A_i+A_i'$, where $A_i$ and $A_i'$ are $(-1)$-curves meeting transversely at one point. A section meets exactly one component of each reducible fiber, at a smooth point of that fiber.
 \item Contracting one of the components of each reducible fiber gives a morphism to $\mathbb F_0$ or $\mathbb F_1$ over $\mathbb{P}^{1}$. The components can be chosen so that the target is $\mathbb F_1$.
 \item There is a plane model $S=\operatorname{Bl}_{q_0,\ldots,q_r}\mathbb P^2$ with $B\equiv h-A_0$, where $h$ is the pullback of a general line on $\mathbb{P}^{2}$ and $A_0$ is the exceptional curve over $q_0$.
\end{enumerate}
\end{lemma}
\begin{proof}
Adjunction on a smooth fiber gives (1). Every component of a reducible fiber has negative square. Adjunction and ampleness of $-K_S$ show that the only negative curves are $(-1)$-curves. Since a fiber has anticanonical degree two, it consists of two such curves; its square determines their intersection. A section has intersection one with the whole fiber and hence meets exactly one component transversely. A multiple irreducible fiber would be $2E$ with $E^2=0$ and $-K_S\cdot E=1$, contrary to adjunction.

Contracting one component of each reducible fiber gives a ruled del Pezzo surface, hence $\mathbb F_0$ or $\mathbb F_1$. Its degree is eight, giving $r=8-d$. If the target is $\mathbb F_0$, switching the choice in one fiber is an elementary transformation to $\mathbb F_1$. The negative section of $\mathbb F_1$ avoids all contraction centers: otherwise its transform on $S$ would have square at most $-2$. Contracting this section gives the plane model in (4). Its centers are distinct and in del Pezzo general position by ampleness of $-K_S$.
\end{proof}

Let $Y=\mathbb{F}_{e}$, $e\in \{0,1\}$, and denote by $s$ and $f$ the class of the minimal section and the ruling class, respectively. Hence,
$$ s^{2}=-e,~s\cdot f=1,~f^{2}=0,~\text{and}~-K_{Y}=2s+(e+2)f. $$

The same notation is used for their pullbacks under a contraction $\pi:S\to Y$. Throughout, $B$ denotes a general fiber of the fixed conic bundle $\beta$, while $F$ denotes the general member of a cylinder pencil.

\begin{definition}\label{pre:tacnodal}
A \emph{tacnodal pair for $\beta$} is a pair of $(-1)$-sections $C,C'$ meeting at a single point with intersection multiplicity two.
\end{definition}

Let $C,C'$ be a tacnodal pair and $D=C+C'$. Then
$$ -K_{S}\cdot(D+K_{S})=0~~\text{and}~~(D+K_{S})^{2}=0, $$
so the Hodge index theorem gives $D\equiv -K_{S}$. Since $S$ is rational, this implies $C+C'\sim -K_{S}$.

\begin{definition}\label{pre:oscnodal}
An \emph{oscnodal pair} for $\beta$ is a pair of sections $C,C'$ with $C^2=-1$ and $(C')^2=1$ meeting at a single point with intersection multiplicity three.
\end{definition}

\begin{lemma}\label{ap:opposite}
Let $C,C'$ be a tacnodal or oscnodal pair for $\beta$, and put $m=C\cdot C'$. Then $C$ and $C'$ meet distinct components of every reducible fiber of $\beta$. Moreover, by contracting the six components of the reducible fibers that meet $C$, we have a morphism $\pi:S\to \mathbb{F}_{1}$ such that
$$ \pi(C)\sim s+3f\quad\text{and}\quad \pi(C')\sim s+(m-2)f. $$
\end{lemma}

\begin{proof}
Let $A_{i}+A_{i}'$ denote the reducible fibers of $\beta$, and assume that $A_{i}$ meets $C$. By contracting $A_{i}$, we have a morphism $\pi:S\to \mathbb{F}_{e}$, where $e=0$ or $1$. Let $k$ be the number of components $A_{i}$ which also meet $C'$, and let $\bar{C}=\pi(C)$ and $\bar{C}'=\pi(C')$. Then $\bar{C}^{2}=5$ and $\bar{C}^{\prime 2}=2m-5+k$. Since $\bar{C}-\bar{C}'$ is numerically equivalent to a multiple of the fiber class, we obtain
$$ 0=5+(2m-5+k)-2(m+k)=-k. $$
Thus, $k=0$. Furthermore, since $\mathbb{F}_{e}$ has a section with an odd self-intersection number, $e$ must be 1.
\end{proof}

\subsection{Cylinder pencils and boundaries}
The description of affine rulings via projective completions is developed in \cite{Miyanishi1981,Russell2001}. For compactifications of the complex affine plane, boundary configurations were studied in \cite{Morrow72}. We recall some basic facts about the completions of cylinders that will be used throughout the proofs. For a cylinder $U\simeq\mathbb A^1\times Z$, since $S$ is rational, the smooth completion of $Z$ is $\mathbb P^1$. The closures of the $\mathbb{A}^{1}$-fibers form a pencil $\mathcal L$, which we call the \emph{cylinder pencil} associated with $U$. Resolving the base locus of the cylinder pencil, we obtain the following diagram:
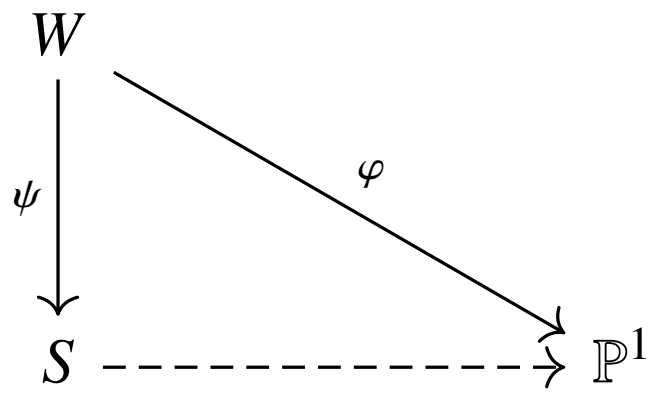
\begin{equation}\label{pre:diagram}
\begin{tikzcd}[
    row sep=1.5cm,
    column sep=3cm,
    font=\large
]
W \arrow[d, "\psi"']
  \arrow[dr, "\varphi"] & \\
S \arrow[r, dashed] & \mathbb P^1
\end{tikzcd}
\end{equation}
where a general fiber of $\varphi$ is isomorphic to $\mathbb P^1$. The boundary $W\setminus \psi^{-1}(U)$ has a unique horizontal component, which is a section of $\varphi$. If this section descends to a curve on $S$, the cylinder pencil $\mathcal{L}$ is base-point-free. Otherwise $\mathcal{L}$ has a unique base point $p$, and every boundary component that is not exceptional over $S$ is vertical with respect to $\varphi$. 

Let $F$ be a general member of the cylinder pencil $\mathcal{L}$. Then $F$ is nef. If $\mathcal L$ has a base point $p$, then $F$ meets the boundary $S\setminus U$ only at $p$. Furthermore, if we denote by $m_{j}$ successive base multiplicities of $F$, then the blow-up formulas yield
\begin{equation}\label{pre:multiplicities}
 F^2=\sum_jm_j^2,\qquad -K_S\cdot F=2+\sum_jm_j.
\end{equation}
In particular, if $\mathcal{L}$ has a base point, then $F^2>0$, so $F$ is nef and big. We say that the cylinder pencil $\mathcal{L}$ is \emph{ample} if $F$ is ample.

\begin{samepage}
\begin{lemma}\label{pre:tree}
On a resolution of a polar cylinder pencil, the support of each fiber has simple normal crossings, and the reduced boundary is a simple normal crossing divisor with tree dual graph. Two smooth boundary components on any smooth completion of the cylinder meet in at most one point.
\end{lemma}
\end{samepage}
\begin{proof}
A $\mathbb P^1$-fibration on a smooth rational surface is obtained from a ruled surface by blow-ups in fibers. Its fiber supports are therefore simple normal crossing trees. A section meets a multiplicity-one component transversely at a smooth point, so adjoining the unique horizontal boundary section introduces no cycle. The boundary is connected, since it is the inverse image of the support of an ample effective divisor. Its dual graph is consequently a tree; compare \cite[Lemma~2.11]{Sawahara2024F}. Two distinct intersections of smooth boundary components would retain a cycle on a common resolution, proving the last assertion.
\end{proof}

\section{Base-point-free pencils}\label{sec:bpf}
Fix a conic bundle $\beta:S\to\mathbb P^1$ on a smooth del Pezzo surface of degree two, with a general fiber $B$. We first construct polar cylinders from pairs of sections, allowing arbitrary conic bundle length, and then determine the length-zero polarizations which admit a base-point-free cylinder pencil.

\subsection{Constructions from sections}

\begin{proposition}\label{bf:two-sections}
Let $\pi:S\to Y=\mathbb{F}_{e}$, with $e\in \{0,1\}$, contract one component $A_{i}$ of each reducible fiber of $\beta$, and put $q_{i}=\pi(A_{i})$. Let $Q_{0},Q_{1}\subset Y$ be sections meeting only at one point, say $p$, and put $k=Q_{0}\cdot Q_{1}$. If
$$ H\equiv-K_{S}+aB+\sum_{i=1}^r\lambda_{i}A_{i} $$
is ample, $a>k-2$, and the coefficients satisfy $\lambda_{i}\ge 0$, with $\lambda_{i}>0$ whenever $q_{i}\in Q_{0}\setminus Q_{1}$, then $S$ contains an $H$-polar cylinder isomorphic to $\mathbb{A}^{1}\times \mathbb{G}_{m} $. Moreover, a general member $F$ of the $H$-polar cylinder is a smooth section of $\beta$, it is not ample, and the adjoint $K_{S}+F$ is not pseudo-effective.
\end{proposition}

\begin{proof}
Let $f$ be the ruling class on $Y$. By adjunction, we have
$$ Q_{0}+Q_{1}\equiv -K_{Y}+(k-2)f~~\text{and}~~Q_{1}-Q_{0}\equiv (Q_{1}^{2}-k)f. $$
Let $T$ be the fiber passing through $p$, and for sufficiently small $\varepsilon>0$, define by
$$ \bar{D}=(1-\varepsilon)Q_{0}+(1+\varepsilon)Q_{1}+\gamma T, $$
where $\gamma=a+2-k-\varepsilon(Q_{1}^{2}-k)$. By assumption, $\bar{D}$ is an effective $\mathbb{R}$-divisor such that $\bar{D}\equiv -K_{Y}+af$. Hence
$$ D=\pi^{\ast}\bar{D}-\sum_{i=1}^{6}(1-\lambda_{i})A_{i}\equiv H. $$
The coefficient of $A_{i}$ is $\lambda_{i}-\varepsilon$ if $q_{i}$ lies on $Q_{0}$ alone, $\lambda_{i}+\varepsilon$ if $q_{i}$ lies on $Q_{1}$ alone, and $1+\lambda_{i}+\gamma$ if $q_{i}=p$. Note that $D$ is effective and
$$ S\setminus \supp(D)\simeq Y\setminus (Q_{0}\cup Q_{1}\cup T). $$
Over the affine ruling base obtained by removing $T$, the complement of $Q_0$ is a trivial affine-line bundle. Translating the polynomial graph of $Q_1$ to zero identifies the complement of this graph with $\mathbb A^1\times\mathbb G_m$. The cylinder projection is to $\mathbb G_m$.

By construction, each $\mathbb{A}^{1}$-fiber of the cylinder is a section over the affine ruling base and extends, by properness, to a section $F$ of $\beta$. It is therefore smooth and rational. It misses one component of every reducible fiber, so it is not ample. Moreover, since $(K_S+F)\cdot B=-1$, $K_{S}+F$ is not pseudo-effective.
\end{proof}

\begin{lemma}\label{bf:smallpairs}
Every conic bundle on a smooth del Pezzo surface of degree two admits a tacnodal or oscnodal pair.
\end{lemma}

\begin{proof}
Choose the plane model $\pi:S\to \mathbb{P}^{2}$ as in Lemma \ref{pre:conic}, with $B\equiv h-A_{0}$. Let
$$ C\equiv-K_{S}-A_{0}=3h-2A_{0}-\sum_{i=1}^{6}A_{i}. $$
Then $C^{2}=-1$ and $-K_{S}\cdot C=1$. By the Riemann-Roch theorem, $\chi(C)=1$. Since $(K_{S}-C)\cdot (-K_{S})=-3$, $h^{2}(C)=0$. Thus $h^{0}(C)\ge 3$, that is, $|C|\neq \emptyset$. Replacing $C$ with a member of $|C|$, we can assume that $C$ is effective. Indeed, $C$ is a $(-1)$-curve. Moreover, $C$ is a section of $\beta$ because $C\cdot B=1$.

Let $\Gamma$ be the image of $C$ on $\mathbb{P}^{2}$. By construction, $\Gamma$ is an irreducible cubic that has a double point at $q_{0}$ and is smooth at the other centers. Since its arithmetic genus is one, the double point is either a node or a cusp. In the cuspidal case, $C$ meets $A_{0}$ at one point with intersection multiplicity two. Hence, $C,A_{0}$ is a tacnodal pair.

If the double point is a node, after a change of coordinates we may assume that $\Gamma$ is given by the equation $x^{3}+y^{3}=xyz$ and $q_{0}=[0:0:1]$.  The three points $[\xi:1:0]$, with $\xi^{3}=-1$, are distinct flexes and they are collinear. Since no three centers are collinear, at least one of the flexes, say $r$, is not a blow-up center. Let $\Gamma'$ be the tangent line of $\Gamma$ at $r$ and let $C'$ be the strict transform of $\Gamma'$ on $S$. Then $C,C'$ is an oscnodal pair.
\end{proof}

For the next two lemmas, let $A_{i}+A_{i}'$ be reducible fibers of $\beta$ and let
$$ H\equiv -K_{S}+aB+\sum_{i=1}^{6}\lambda_{i}A_{i},~~a>0,~~0\le \lambda_{i}<1, $$
be ample.

\begin{lemma}\label{bf:tacnodal}
If $\beta$ admits a tacnodal pair, then $S$ contains an $H$-polar cylinder for every conic bundle length.
\end{lemma}

\begin{proof}
Let $C_{0},C_{1}$ be a tacnodal pair. Then by Lemma \ref{ap:opposite}, the sections meet distinct components of every reducible fiber of $\beta$. Now we specify which component of each reducible fiber is to be contracted. We contract $A_{i}$ if $\lambda_{i}>0$, and the component meeting $C_{1}$ otherwise. The images $Q_{0}, Q_{1}$ of $C_{0},C_{1}$ meet only at one point, with intersection multiplicity two. Every center lies on one of them and a center on $Q_{0}$ alone has positive $\lambda_{i}$. Therefore Proposition \ref{bf:two-sections} applies for every $a>0$.
\end{proof}

\begin{lemma}\label{bf:aone}
If $a>1$, then $S$ contains an $H$-polar cylinder for every conic bundle length.
\end{lemma}

\begin{proof}
By Lemma \ref{bf:smallpairs}, there is a tacnodal pair or oscnodal pair for $\beta$. Choose the contracted components as in the proof of Lemma \ref{bf:tacnodal}. The images of sections still meet only at one point and have an intersection multiplicity $k\leq3$. Then Proposition \ref{bf:two-sections} applies because $a>k-2$.
\end{proof}

In Lemmas \ref{bf:tacnodal} and \ref{bf:aone}, we construct the $H$-polar cylinders with non-ample pencils. Indeed, the constructions in both lemmas are based on Proposition \ref{bf:two-sections}. It is therefore natural to ask whether there exists an $H$-polar cylinder with an ample pencil. This question is addressed in Section \ref{sec:ample} (see Proposition \ref{ap:construction} and Corollary \ref{thm:ample big a}).

\subsection{The base-point-free criterion}
For the remainder of this section, the polarization has length zero, ~$H_a=-K_S+aB$. Let $D$ be an effective $\mathbb{R}$-divisor defining an $H_{a}$-polar cylinder, that is, $D\equiv H_{a}$ and $S\setminus \supp D$ is a cylinder. We call $D$ an \emph{$H_{a}$-polar boundary} of the cylinder. The first restriction concerns vertical boundary coefficients.

\begin{lemma}\label{bf:vertical-bound}
Every $\beta$-vertical component of an $H_a$-polar boundary has coefficient at most $a$.
\end{lemma}

\begin{proof}
If a smooth fiber $T$ had coefficient greater than $a$ in a polar divisor $D$, then $D-aT$ would be an effective anticanonical divisor with the same cylindrical complement, contrary to \cite[Theorem~1.2.3]{Cheltsov2017}. If a component $E$ of a reducible fiber $E+E'$ had coefficient greater than $a$, then $D-aE$ would have the same complement and class $-K_S+aE'$, contrary to \cite[Theorem~5.2.3]{Cheltsov2017}.
\end{proof}

Let $U$ be an $H_{a}$-polar cylinder and $\mathcal{L}$ the cylinder pencil associated with $U$. In general, $\mathcal{L}$ need not coincide with $|B|$, where $B$ is a general fiber of the conic bundle $\beta$. The following proposition gives a necessary and sufficient condition under which these two pencils coincide. Subsequently, in Lemma \ref{bf:unique-ruling}, we show that every base-point-free cylinder pencil must be $|B|$.

\begin{proposition}\label{bf:fixed-section}
Let $C$ be a section of $\beta$. An $H_a$-polar cylinder whose projection extends to $\beta$ and whose horizontal boundary component is $C$ exists if and only if
\begin{equation}\label{bf:section-bound}
 a>C^2+4.
\end{equation}
When this inequality holds, the cylinder may be chosen isomorphic to $\mathbb A^2$.
\end{proposition}
\begin{proof}
Let $A_{i}+A_{i}'$ be reducible fibers of $\beta$, and assume that each $A_{i}$ meets $C$. Let $D$ be an effective $\mathbb{R}$-divisor defining an $H_{a}$-polar cylinder, that is, $U=S\setminus \supp D$ is an $H_{a}$-polar cylinder. Then $D$ has the form
$$ D=2C+\sum_{i=1}^6(x_iA_i+y_iA_i')+\sum_jz_jT_j, $$
where $T_j$ are smooth fibers. By intersecting both sides of the equality above with $A_{i}'$, we have $x_{i}-y_{i}=1$. Thus, intersecting with $C$ and using adjunction, we have
$$ a=C^2+4+\sum_i y_i+\sum_jz_j. $$
The affine base omits at least one point of $\mathbb P^1$, so the boundary contains a complete fiber. Hence some $y_i$ or $z_j$ is positive, proving the strict inequality.

Conversely, contract $A_i$ and write $Q=\pi(C)$. Then $Q^2=C^2+6$ and $-K_Y\equiv2Q+(2-Q^2)f$. For a smooth fiber $T$ avoiding the centers, put $t=a-C^2-4>0$. The divisor
\begin{equation*}
 D=2C+\sum_iA_i+tT\equiv-K_S+aB
\end{equation*}
has complement $Y\setminus(Q\cup\pi(T))$. This is a trivial affine-line bundle over $\mathbb A^1$, hence an affine plane.
\end{proof}

\begin{lemma}\label{bf:unique-ruling}
Every base-point-free pencil of an $H_a$-polar cylinder induces $\beta$, up to an automorphism of the base.
\end{lemma}

\begin{proof}
Let $D$ be an effective $\mathbb{R}$-divisor defining an $H_{a}$-polar cylinder with a base-point-free pencil. Let $F$ be a general member of the cylinder pencil and $C$ its horizontal boundary section. If the ruling differs from $\beta$, then $b=F\cdot B$ is a positive integer. The coefficient of $C$ in the polar boundary is $c=D\cdot F=2+ab>2$. Since $D\cdot B=2$, it follows that $C\cdot B=0$. Lemma~\ref{bf:vertical-bound} gives $c\leq a$, contradicting $c=2+ab>a$.
\end{proof}

Now we can give a criterion for base-point-free pencils of an $H_{a}$-polar cylinder.

\begin{theorem}\label{bf:characterization}
Let $\beta:S\to\mathbb P^1$ be a conic bundle on a smooth del Pezzo surface of degree two, with a general fiber $B$, and let $a>0$. Put $H_a=-K_S+aB$. Then $S$ contains an $H_a$-polar cylinder with a base-point-free pencil if and only if $a>3$. Every such pencil induces $\beta$, up to an automorphism of the base. In this case, the cylinder may be chosen isomorphic to $\mathbb A^2$.
\end{theorem}

\begin{proof}
Assume that there exists an $H_{a}$-polar cylinder with a base-point-free pencil. By Lemma \ref{bf:unique-ruling}, every base-point-free pencil of an $H_{a}$-polar cylinder must induce $\beta$. Let $C$ be a section of $\beta$. Then $C^{2}\ge -1$. Therefore, by Proposition \ref{bf:fixed-section}, we obtain $a>3$.

Conversely, assume that $a>3$. By Lemma \ref{pre:conic}, there exists a section $C$ of $\beta$ with $C^{2}=-1$. Hence, applying Proposition \ref{bf:fixed-section}, we have an $H_{a}$-polar cylinder with a base-point-free pencil.
\end{proof}

\section{Non-ample pencils}\label{sec:nonample}
In this section, we establish a criterion for the existence of $H_a$-polar cylinders with non-ample pencils, where $H_a=-K_S+aB$. For $0<a\leq 1$, the necessary condition is obtained in two steps. After shrinking the cylinder, a non-ample pencil gives rise to an $H_{a}$-polar boundary with a coefficient greater than one, which in turn forces $\beta$ to admit a tacnodal pair. The corresponding adjoint criterion then follows from the nefness and bigness of $K_S+F$ when $F$ is ample.

\begin{lemma}[cf. {\cite[Lemma 4.2]{Kim2021}}] \label{na:shrinking}
Removing finitely many fibers of an $H$-polar cylinder preserves its polarity and its pencil.
\end{lemma}
\begin{proof}
Write $U=S\setminus\supp(D)\simeq\mathbb A^1\times Z$, with $D\equiv H$. A coordinate on the completion $\mathbb P^1$ of $Z$ may be chosen with pole outside $Z$. A polynomial vanishing at precisely the points to be removed pulls back to a rational function $g$ whose poles lie in $\supp(D)$. For sufficiently small $\varepsilon>0$, the effective divisor ~$D+\varepsilon\operatorname{div}(g)$ has the same class and its support adds exactly the closures of those fibers.
\end{proof}

\begin{lemma}\label{na:feather}
If an $H_a$-polar cylinder pencil is not ample, then its polar boundary can be chosen to have a coefficient greater than one, after finitely many cylinder fibers are removed.
\end{lemma}
\begin{proof}
For a base-point-free pencil, the horizontal boundary section already has coefficient
\begin{equation*}
D\cdot F=2+a(B\cdot F)\geq2.
\end{equation*}

Suppose instead that the pencil has a proper base point $p$. The movable class $F$ is nef with $F^2>0$. Since the Mori cone is generated by $(-1)$-curves, some such curve $E$ has $F\cdot E=0$. Hodge index and adjunction show that every $F$-trivial curve is a $(-1)$-curve. Two of them cannot meet, since their sum would be an $F$-trivial effective divisor of nonnegative square. They avoid $p$, where a general pencil member has positive local intersection with every curve through $p$.

Lemma~\ref{na:shrinking} makes $E$ a boundary component. On a resolution $\psi:W\to S$, the exceptional divisor $R$ over ~$p$ is connected and disjoint from $E$. Every boundary curve meeting $E$ has positive intersection with ~$F$, hence passes through $p$, and its transform meets $R$. Two such neighbors, or two intersections with one neighbor, would create a cycle in the boundary graph. Lemma~\ref{pre:tree} excludes this. It also gives simple normal crossings along $E$; since $\psi$ is an isomorphism there, these intersections are transverse on ~$S$.

As $D\cdot E>0$, there is exactly one neighboring boundary curve $C$, meeting $E$ once. If their coefficients are $\delta_E$ and $\delta_C$, then
\begin{equation*}
 \delta_C=\delta_E+D\cdot E
 =\delta_E+1+a(B\cdot E)>1. \qedhere
\end{equation*}
\end{proof}

\begin{lemma}\label{na:large-coefficient}
Suppose $0<a\leq1$. If an $H_a$-polar boundary has a coefficient greater than one, then $\beta$ admits a tacnodal pair.
\end{lemma}

\begin{proof}
Let $D$ be an $H_{a}$-polar boundary with a coefficient greater than one, and let $C$ be a component of $D$ with the coefficient $c>1$. By Lemma \ref{bf:vertical-bound}, $C$ is horizontal with respect to $\beta$, and $C\cdot B=1$ because $2=D\cdot B\ge c(C\cdot B)$. Therefore, $C$ is a smooth rational section of $\beta$. Let $A_{i}+A_{i}'$ be reducible fibers of $\beta$, and assume that each $A_{i}$ meets $C$. If $A_{i}$ does not belong to the boundary, then we have a contradiction,
$$ 1=D\cdot A_{i}\ge c. $$
Hence, every $A_{i}$ belongs to the boundary. Contracting $A_{i}$, we obtain a morphism $\pi:S\to Y=\mathbb{F}_{e}$, $e\in \{0,1\}$. The image $Q=\pi(C)$ contains all centers, so the image of the boundary $\bar{D}\equiv -K_{Y}+af$ has the same cylindrical complement. Write $Q\equiv s+bf$, with $s^{2}=-e$. The inequalities $C^{2}\ge -1$ and $\bar{D}\cdot(s+ef)\ge cQ\cdot (s+ef)$ give
$$ 2b-e=C^{2}+6\ge 5\quad \text{and}\quad cb\le e+2+a. $$
For $e=0$, they imply $b\ge 3$ and $3<cb\le a+2\le 3$ which is a contradiction. Thus, $e=1$, $b\ge 3$, and $cb\le a+3\le 4$. It follows that $b=3$ and $C^{2}=-1$.

Furthermore, the negative section $s$ lies in the boundary. Otherwise $1+a=\bar{D}\cdot s\ge 2c>2$. By Lemma \ref{pre:tree}, the two smooth boundary curves $Q$ and $s$ cannot meet at two distinct points. Since $Q\cdot s=2$, they are tangent at a single point. The section $s$ avoids the centers, since its transform on a del Pezzo surface cannot have square at most $-2$. Its transform $C_0$ is a $(-1)$-section and $C+C_0\sim-K_S$, giving the required tacnodal pair.
\end{proof}

\begin{proposition}\label{na:ample-adjoint}
Let $S$ be a smooth del Pezzo surface of degree $d\leq 3$. If $F$ is a general member of an ample cylinder pencil, then the adjoint $K_S+F$ is nef and big.
\end{proposition}

\begin{proof}
Let $L=K_{S}+F$. For every $(-1)$-curve $E$, $L\cdot E=F\cdot E-1\ge 0$. Thus, $L$ is nef. Assume that $L^{2}=0$. By the Kodaira vanishing and Riemann--Roch theorems, we have
$$ h^{0}(L)=1+\frac{1}{2}(-K_{S}\cdot L)\ge 2. $$
Write $|L|=|M|+E$, where $|M|$ is the moving part and $E$ is the fixed part. Since $L$ is nef, $L\cdot M=0$ and $M^{2}=0$. Hence $|M|$ is base-point-free and defines, after Stein factorization, a fibration $\alpha:S\to \mathbb{P}^{1}$. Let $A$ be a general fiber of $\alpha$. Then $M\sim mA$ for some positive integer $m$ and $-K_{S}\cdot A=2$ because $A$ is a smooth rational curve.  Note that $h^{0}(L)=h^{0}(M)=m+1$. Thus, we have
$$ m+1=1+\frac{1}{2}(2m+(-K_{S}\cdot E)). $$
This implies that $-K_{S}\cdot E=0$, that is, $E=0$. Therefore, $L\sim mA$ and $F\cdot A=2$. Now consider the formulae \eqref{pre:multiplicities}. By direct calculation, we obtain 
$$ L^{2}=d-4+\sum_{j}m_{j}(m_{j}-2). $$
Since $F\cdot A=2$, $0\le m_{j}\le 2$ for all $j$. Therefore,
$$ 0=L^{2}=d-4-\#\{j : m_{j}=1\}<0 $$
which is a contradiction. Hence, $L^{2}>0$ and $L$ is big.
\end{proof}

\begin{theorem}\label{na:characterization}
Let $\beta:S\to\mathbb P^1$ be a conic bundle on a smooth del Pezzo surface of degree two, with fiber class $B$, and let $a>0$. Put $H_a=-K_S+aB$. Then the following conditions are equivalent:
\begin{enumerate}
 \item $S$ contains an $H_a$-polar cylinder with a non-ample general pencil member;
 \item $S$ contains an $H_a$-polar cylinder whose general pencil member $F$ has a non-big adjoint $K_S+F$;
 \item Either $a>1$ or $\beta$ admits a tacnodal pair.
\end{enumerate}
\end{theorem}
\begin{proof}
For $a\leq1$, Lemmas~\ref{na:feather} and~\ref{na:large-coefficient} give a tacnodal pair from a non-ample pencil, proving $(1)\Rightarrow(3)$. Furthermore, the constructions in Lemmas~\ref{bf:tacnodal} and~\ref{bf:aone} give $(3)\Rightarrow(2)$: by Proposition~\ref{bf:two-sections}, the cylinder is isomorphic to $\mathbb A^1\times\mathbb G_m$ and has a smooth rational general member with a non-pseudo-effective adjoint. Finally, $(2)\Rightarrow(1)$ follows from Proposition~\ref{na:ample-adjoint}.
\end{proof}

\section{Cylinders with ample pencils}\label{sec:ample}
In the notation of the preceding sections, Theorem~\ref{na:characterization} shows that if $0<a\leq1$ and $\beta$ admits no tacnodal pair, then the pencil of any $H_a$-polar cylinder has an ample general member. This section begins with an example of an ample pencil with all polar boundary coefficients less than one, in contrast to Lemma~\ref{na:feather}. We then study the existence of $H_a$-polar cylinders with ample pencils in both ranges of $a$.

\begin{definition}\label{ap:six}
A cylinder pencil with a base point $p$ satisfies the \emph{six-section condition} if six pairwise disjoint smooth curves $T_1,\ldots,T_6\subset S$ avoid $p$ and become sections of the induced $\mathbb P^1$-fibration after the pencil is resolved.
\end{definition}
Such curves satisfy $F\cdot T_i=1$. If $F$ is ample, Proposition~\ref{na:ample-adjoint} implies that
\begin{equation*}
0\leq(K_S+F)\cdot T_i=1-(-K_S\cdot T_i).
\end{equation*}
Since $-K_S\cdot T_i$ is a positive integer, $T_i^2=-1$ for each $i$. The following example shows that a polar boundary need not have a coefficient greater than one when the pencil has an ample general member, even if the six-section condition holds.

\begin{example}\label{ap:counterexample}
In $\mathbb P^2_{X,Y,Z}$, put
$\Delta=Z(XY-Z^2),\ N=(Z^2-X^2)Y+XZ^2,\ M=(2X^2-Z^2)Y-2XZ^2$. Consider the pencil
\begin{equation*}
 \mathcal L=
 \left\langle
 M\Delta^5,\,
 \prod_{i=1}^6(N-i\Delta)
 \right\rangle
 \subset\vert\mathcal O_{\mathbb P^2}(18)\vert.
\end{equation*}
Its two specified members are $\Gamma+5Q_0+5L_0$ and $\Gamma_1+\cdots+\Gamma_6$, where
\begin{equation*}
 L_0=\{Z=0\},\
 Q_0=\{XY-Z^2=0\},\
 \Gamma=\{M=0\},\
 \Gamma_i=\{N-i\Delta=0\}.
\end{equation*}
The curves $\Gamma$ and $\Gamma_i$ are cubic curves, each having multiplicity two at $q_0=(0:1:0)$. For $1\leq i\leq6$, let
\begin{equation*}
 q_i=\bigl(i(2i^2-1):2i:2i^2-1\bigr).
\end{equation*}
Among $q_1,\ldots,q_6$, the cubic $\Gamma$ passes through all six points, while each $\Gamma_i$ passes only through $q_i$. The seven points are in del Pezzo general position. Let $\sigma:S=\operatorname{Bl}_{q_0,\ldots,q_6}\mathbb P^2 \to \mathbb P^2$.
Then $S$ is a smooth del Pezzo surface of degree two. Write $h$ for the pullback of the line class, and $e_0,E_i$ for the exceptional curves over $q_0,q_i$, respectively. Denote the strict transforms of $L_0,Q_0,\Gamma,\Gamma_i$ by $L,Q,G,A_i$. Their classes are
\begin{equation*}
 L\sim h-e_0,\
 Q\sim2h-e_0,\
 G\sim3h-2e_0-\sum_iE_i,\
 A_i\sim3h-2e_0-E_i.
\end{equation*}

The same notation $\mathcal L$ will be used for the pencil induced on $S$, which is generated by
\begin{equation*}
 F_0=G+5Q+5L,\
 F_\infty=\sum_iA_i.
\end{equation*}
Its general member $F$ therefore satisfies $F\sim18h-12e_0-\sum_iE_i$. To see that $F$ is ample, factor $\sigma$ through ~$Y=\operatorname{Bl}_{q_0}\mathbb P^2\simeq\mathbb F_1$. If $\pi:S\to Y$ is the resulting morphism and $s,f$ are the negative section and ruling class of $Y$, then
\begin{equation*}
 F\sim6s+18f-\sum_iE_i=-K_S+\pi^*(4s+15f).
\end{equation*}
Since $4s+15f$ is ample on $Y$, its pullback is nef. Thus $F$ is ample, being the sum of the ample class $-K_S$ and a nef class. Moreover, $K_S+F=\pi^*(4s+15f)$ is nef and big, and
\begin{equation*}
 F^2=174,\
 -K_S\cdot F=36,\
 (K_S+F)^2=104,\
 F\cdot E_i=1.
\end{equation*}

The remaining base locus is supported at $p=(1:0:0)$. Let $\psi:W\to S$ resolve it, and let $\varphi:W\to\mathbb P^1$ be the induced morphism. In local coordinates $t=Z/X$ and $w=Y/X$ at $p$, the polynomials defining the pencil become
\begin{equation*}
 \Delta=t(w-t^2),\
 N=(t^2-1)w+t^2,\
 M=(2-t^2)w-2t^2.
\end{equation*}
The successive base multiplicities are
\begin{equation*}
 (6,6,6,6,5,1,1,1,1,1).
\end{equation*}
Label the exceptional curves $P_1,\ldots,P_{10}$ in creation order. The first four centers are the successive common points of $Q,G,A_1,\ldots,A_6$. After these four blow-ups, $Q$, $G$, and the common point of the $A_i$ occupy three distinct points of $P_4$. The fifth center is this common point of the $A_i$. These first five centers are free. The final five centers are
\begin{equation*}
 P_4\cap P_5,\
 P_5\cap P_6,\
 P_5\cap P_7,\
 P_5\cap P_8,\
 P_5\cap P_9.
\end{equation*}
The strict transform $\widetilde F$ satisfies $\widetilde F^2=0$ and $-K_W\cdot\widetilde F=2$. Each $E_i$ avoids the centers of $\psi$ and satisfies $\widetilde F\cdot E_i=1$. Consequently, $\varphi$ is a $\mathbb P^1$-fibration, and the $E_i$ are six pairwise disjoint $(-1)$-sections. Suppressing strict-transform notation, the two singular fibers are
\begin{align*}
 &\varphi^{-1}(0)
   =5(L+P_1+P_2+P_3+P_4+Q)+G
     +4P_6+3P_7+2P_8+P_9,\\
 &\varphi^{-1}(\infty)
   =P_5+\sum_iA_i.
\end{align*}
Figure~\ref{fig:singular-fibers} shows their configurations and intersections with the sections.

\begin{figure}[htbp]
\centering
\begin{tikzpicture}[
    scale=0.8, transform shape,
    x=0.88cm,
    y=0.85cm,
    every node/.style={font=\small},
    vertex/.style={
        circle,
        draw=black,
        fill=white,
        line width=0.5pt,
        inner sep=1.7pt
    },
    marked/.style={
        circle,
        fill=black,
        inner sep=1.7pt
    },
    section/.style={
        rectangle,
        draw=black,
        fill=white,
        line width=0.5pt,
        inner sep=1.9pt
    },
    edge/.style={line width=0.5pt}
]

\node[anchor=west] at (-6,5.5)
    {$\varphi^{-1}(0)$};

\foreach \id/\lab/\xx/\sq/\mm in {
    l/L/-6/-1/5,
    pone/P_1/-4.5/-2/5,
    ptwo/P_2/-3/-2/5,
    pthree/P_3/-1.5/-2/5,
    psix/P_6/1.5/-2/4,
    pseven/P_7/3/-2/3,
    peight/P_8/4.5/-2/2,
    pnine/P_9/6/-2/1
}{
    \node[vertex] (\id) at (\xx,4) {};
    \node[above=5pt] at (\id) {$\lab$};
    \node[below=5pt] at (\id)
        {\scriptsize $(\sq;\mm)$};
}

\node[vertex] (pfour) at (0,4) {};
\node at (-0.7,4.8) {$P_4$};
\node at (-0.7,4.4) {\scriptsize $(-3;5)$};

\node[vertex] (q) at (0,5.5) {};
\node[right=6pt] at (q) {$Q$};
\node[left=6pt] at (q) {\scriptsize $(-1;5)$};

\node[vertex] (g) at (0,0) {};
\node[left=6pt] at (g) {$G$};
\node at (-0.65,-0.45) {\scriptsize $(-5;1)$};

\draw[edge]
    (l)--(pone)--(ptwo)--(pthree)--(pfour)
    --(psix)--(pseven)--(peight)--(pnine);
\draw[edge] (q)--(pfour)--(g);

\node[marked] (psection) at (9.5,4) {};
\node[above=5pt] at (psection) {$P_{10}$};
\node[right=6pt] at (psection) {\scriptsize $-1$};

\node[vertex] (pfive) at (9.5,0) {};
\node at (10.05,0.35) {$P_5$};
\node at (10.1,-0.2) {\scriptsize $(-6;1)$};

\node[anchor=west] at (6.3,-3.35)
    {$\varphi^{-1}(\infty)$};

\draw[edge] (pnine)--(psection)--(pfive);

\foreach \i/\yy in {
    1/2.5,
    2/1.5,
    3/0.5,
    4/-0.5,
    5/-1.5,
    6/-2.5
}{
    \node[section] (e\i) at (3,\yy) {};
    \node[vertex] (a\i) at (6.3,\yy) {};

    \draw[edge,dashed] (g)--(e\i)--(a\i);
    \draw[edge] (a\i)--(pfive);

    \node[above right=4pt] at (e\i) {$E_{\i}$};
    \node[above left=4pt] at (a\i)
        {$A_{\i}$ {\scriptsize $(-1;1)$}};
}

\end{tikzpicture}
\caption{The two singular fibers of $\varphi$. Open circles denote fiber components, labeled by their self-intersection and fiber multiplicity $(C^2;m_C)$. The filled circle denotes the horizontal boundary section $P_{10}$, and squares denote the six sections $E_i$. These seven sections have self-intersection ~$-1$. Dashed edges indicate intersections involving the $E_i$.}
\label{fig:singular-fibers}
\end{figure}
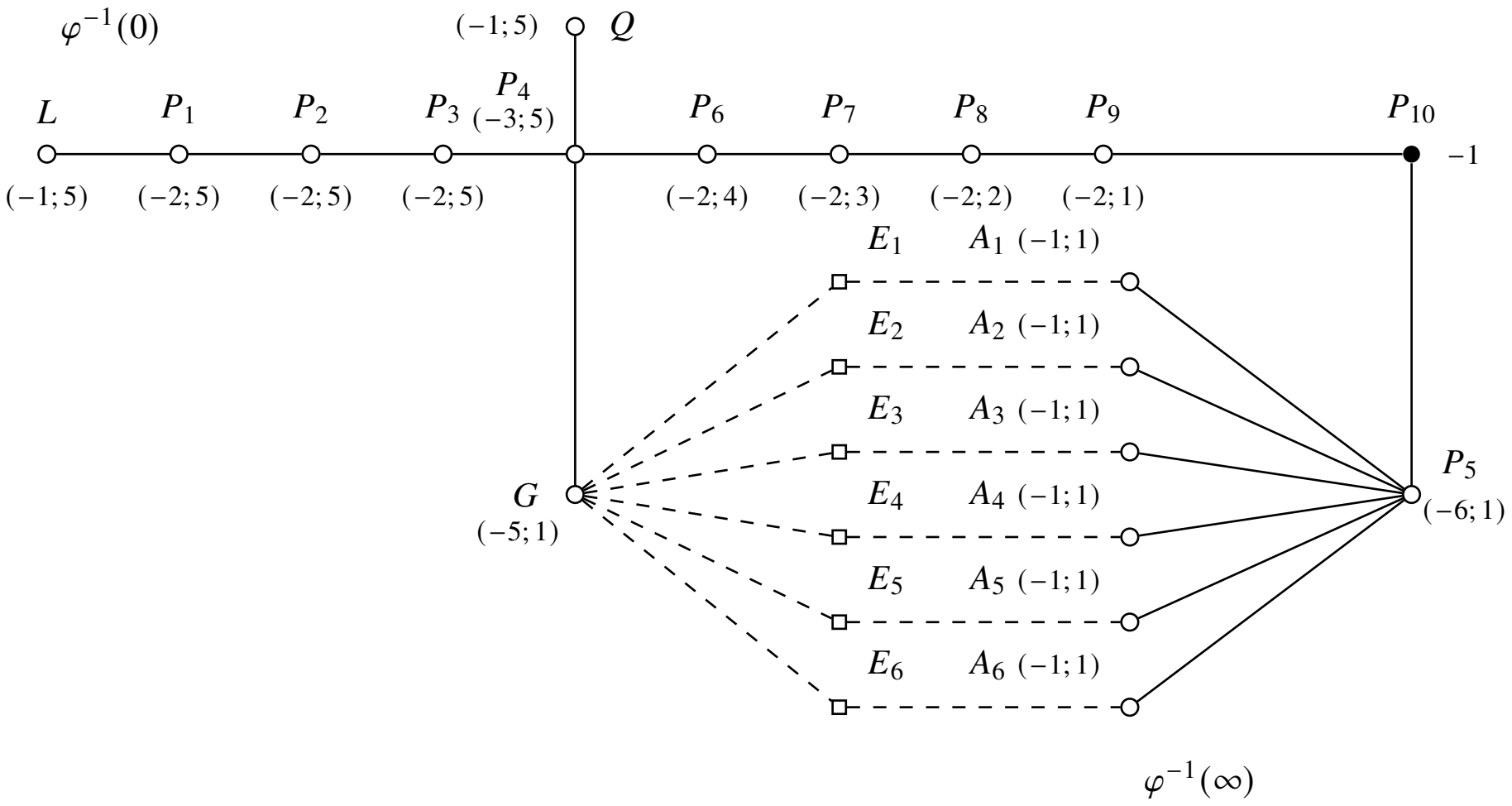

Contract the vertical boundary components to obtain a morphism $\eta:W\to T$. In the pole fiber, contract $A_1,\ldots,A_6$, leaving the image of $P_5$ as a fiber $f_\infty$ of square zero. In the zero fiber, contract the following curves in order:
\begin{equation*}
 L,\ P_1,\ P_2,\ P_3,\ Q,\ P_4,\ P_6,\ P_7,\ P_8,\ G.
\end{equation*}
Each curve has square $-1$ when contracted, and the image of $P_9$ becomes a fiber $f_0$ of square zero. The curve $P_{10}$ is disjoint from all contracted curves, so its image $\Sigma$ remains a $(-1)$-section. It follows that $T\simeq\mathbb F_1$, with negative section $\Sigma$, and $\varphi$ factors through its ruling $\rho:T\to\mathbb P^1$. Set
\begin{equation*}
 U=S\setminus
 \left(Q\cup L\cup G\cup\bigcup_iA_i\right).
\end{equation*}
The complement of $\psi^{-1}(U)$ consists precisely of $P_{10}$ and the supports of the two singular fibers. Since every curve contracted by $\eta$ lies in this complement, the two birational morphisms restrict to isomorphisms
\begin{equation*}
 U\simeq\psi^{-1}(U)
 \simeq T\setminus(\Sigma\cup f_0\cup f_\infty).
\end{equation*}
To identify this open surface, restrict the ruling $\rho$ to $\mathbb P^1\setminus\{0,\infty\}\simeq\mathbb G_m$. The complement of the negative section is the total space of a line bundle over this base. Since $\operatorname{Pic}(\mathbb G_m)=0$, the line bundle is trivial. Hence
\begin{equation*}
 U\simeq\mathbb A^1\times\mathbb G_m.
\end{equation*}
The cylinder projection is induced by $\rho$, and its pencil on $S$ is exactly $\mathcal L$. The images $\overline E_i$ on $T$ satisfy
\begin{equation*}
 \overline E_i^2=1,\
 \overline E_i\cdot\Sigma=0,\
 \overline E_i\sim\Sigma+f_T,
\end{equation*}
where $f_T$ is the ruling class of $T$. Indeed, the contractions of $A_i$ and $G$ each increase $E_i^2$ by one. All six image sections pass through $\eta(G)\in f_0$. Let $\beta:S\to\mathbb P^1$ be the conic bundle induced by the pencil of lines through $q_0$, with fiber class $B=h-e_0$. The effective divisor
\begin{equation*}
 D=\frac12Q+\frac14L+\frac9{10}G
   +\frac1{10}\sum_iA_i
 \equiv-K_S+\frac{11}{4}B
\end{equation*}
has support $S\setminus U$, and all its coefficients are strictly less than one. The class $H_{11/4}=-K_S+\frac{11}{4}B$ is ample and has Fujita invariant one. Its normalized adjoint class is
\begin{equation*}
 K_S+H_{11/4}\equiv\frac{11}{4}B,
\end{equation*}
with no additional fiber-component terms, so its conic bundle length is zero. Therefore, $U$ is an $H_{11/4}$-polar cylinder whose pencil $\mathcal L$ has an ample general member and the six disjoint $(-1)$-sections $E_1,\ldots,E_6$.
\end{example}

\subsection{Existence of cylinders with ample pencils}
Tacnodal and oscnodal pairs give partial existence criteria for $H_a$-polar cylinders with ample pencils in the two ranges of $a$.
\medskip

In Lemmas \ref{bf:tacnodal} and \ref{bf:aone}, we prove that if $a>1$ or if there exists a tacnodal pair for $\beta$, then $S$ contains an $H_{a}$-polar cylinder with a non-ample pencil. In the length zero case, we establish an analogous result for an $H_{a}$-polar cylinder with an ample pencil.

\begin{proposition}\label{ap:construction}
Let $C,C'$ be a tacnodal or oscnodal pair for $\beta$, and put $m=C\cdot C'$. For every $a>m-2$, the surface $S$ contains an $H_a$-polar cylinder isomorphic to $\mathbb A^1\times\mathbb G_m$ whose pencil has an ample general member.
\end{proposition}

\begin{proof}
Write the reducible fibers of $\beta$ as $A_i+A_i'$, where $C$ meets $A_i$. Let $p$ be the common point of $C$ and $C'$, and let $L$ be the fiber through $p$. By Lemma~\ref{ap:opposite}, $L$ is smooth, and contracting $A_1,\ldots,A_6$ gives a morphism $\pi:S\to Y=\mathbb F_1$ with
\begin{equation*}
 \pi(C)\sim s+3f,\qquad \pi(C')\sim s+(m-2)f.
\end{equation*}
The points $q_i=\pi(A_i)$ lie on $\pi(C)$ on distinct ruling fibers and avoid both $\pi(C')$ and $\pi(L)$.

Choose a coordinate $u$ on $\mathbb P^1\setminus\{\beta(p)\}$. Since $\pi(C)-\pi(C')\sim(5-m)f$, there is a rational function $w$ on $Y$ such that
\begin{equation}\label{ap:wdiv}
 \operatorname{div}(w)=\pi(C)-\pi(C')-(5-m)\pi(L).
\end{equation}
On each fiber other than $\pi(L)$, the function $w$ has a simple zero on $\pi(C)$ and a simple pole on $\pi(C')$. Thus $(u,w)$ are affine coordinates on $Y\setminus(\pi(C')\cup\pi(L))$, with $q_i=(u_i,0)$. Put $r=u+w$, and let $\Gamma_i$ be the strict transform on $S$ of the closure of the line $r=u_i$ in $Y$. This line meets $\pi(C)$ transversely at $q_i$ and passes through no other $q_j$. Along $\pi(L)$, the function $w$ has a pole of order $5-m\geq2$, whereas $u$ has a simple pole. The pole divisor of $r$ is therefore $\pi(C')+(5-m)\pi(L)\sim s+3f$. It follows that
\begin{equation*}
 C\sim s+3f-\sum_{i=1}^6 A_i,\qquad \Gamma_i\sim s+3f-A_i.
\end{equation*}
The section $\pi(\Gamma_i)$ is disjoint from $\pi(C')$ away from $\pi(L)$. Since $\pi(\Gamma_i)\cdot\pi(C')=m$, its unique point on $\pi(L)$ is $\pi(p)$. Let $R(r)=\prod_{i=1}^6(r-u_i)$ and put $v=w/R(r)$. At $q_i$, all factors of $R(r)$ except $r-u_i$ are nonzero, so $w=R(r)v$ gives the usual blow-up chart complementary to $\Gamma_i$. Hence $(r,v)$ are affine coordinates on $S\setminus(C'\cup L\cup\bigcup_i\Gamma_i)$. In these coordinates $C$ is given by $v=0$, and therefore
\begin{equation*}
 U=S\setminus\left(C\cup C'\cup L\cup\bigcup_{i=1}^6\Gamma_i\right)
 \simeq\mathbb A^1\times\mathbb G_m.
\end{equation*}

The cylinder projection is given by $v$. Since $w$ and $R(r)$ both vanish simply at each $q_i$, equation~\eqref{ap:wdiv} gives $\operatorname{div}(v)=F_0-F_\infty$, where
\begin{equation*}
 F_0=C+5C'+5(5-m)L,\qquad F_\infty=\sum_{i=1}^6\Gamma_i.
\end{equation*}
The general member $F$ of this pencil satisfies
\begin{equation}\label{ap:ample-class}
 F\sim6s+18f-\sum_{i=1}^6 A_i=-K_S+\pi^*(4s+15f).
\end{equation}
Since $4s+15f$ is ample on $Y$, its pullback $K_S+F$ is nef and big. As $-K_S$ is ample, so is $F$. The same formula gives $F^2=174$, $(K_S+F)^2=104$, $B\cdot F=6$, and $F\cdot A_i=1$. The members $F_0$ and $F_\infty$ meet only at $p$, which lies on none of the $A_i$. Thus the $A_i$ give six disjoint sections of the resolved pencil. Finally, the classes of $C$ and $C'$ give $C+C'\sim-K_S+(m-2)B$. Adding $\delta(F_\infty-F_0)$ to $C+C'+(a+2-m)L$ gives
\begin{equation*}
 D_\delta=(1-\delta)C+(1-5\delta)C'+\delta\sum_{i=1}^6\Gamma_i+\bigl(a+2-m-5(5-m)\delta\bigr)L\equiv H_a.
\end{equation*}
Since $a>m-2$, all coefficients are positive for sufficiently small $\delta>0$. Hence $U=S\setminus\supp(D_\delta)$ is $H_a$-polar.
\end{proof}

\begin{corollary}\label{thm:ample big a}
If $a>1$, then $S$ contains an $H_{a}$-polar cylinder with an ample pencil. In particular, the cylinder can be chosen so that its pencil satisfies the six-section condition.
\end{corollary}

\begin{proof}
By Lemma \ref{bf:smallpairs}, there always exists a tacnodal or oscnodal pair for $\beta$. Hence, by Proposition \ref{ap:construction}, there exists an $H_{a}$-polar cylinder with an ample pencil. Furthermore, by the proof of Proposition \ref{ap:construction}, the cylinder pencil satisfies the six-section condition.
\end{proof}

We now turn to the existence of an $H_{a}$-polar cylinder with an ample pencil in the case where $0<a\le 1$.

\begin{proposition}\label{ap:low-degree}
Suppose $0<a\leq1$. Then $S$ contains an $H_a$-polar cylinder whose pencil has an ample general member $F$ satisfying $B\cdot F\leq6$ if and only if $\beta$ admits a tacnodal pair.
\end{proposition}

\begin{proof}
If $\beta$ admits a tacnodal pair, Proposition~\ref{ap:construction} gives the required cylinder, and \eqref{ap:ample-class} gives $B\cdot F=6$. Conversely, suppose that an $H_a$-polar cylinder has an ample general pencil member $F$ with $k=B\cdot F\leq6$. Write the reducible fibers of $\beta$ as $A_i+A_i'$, choosing $A_i$ so that $F\cdot A_i\leq F\cdot A_i'$, and put $c_i=F\cdot A_i$. Let ~$p_1,\ldots,p_N$ be the successive base points of the pencil, with multiplicities $m_1\geq\cdots\geq m_N$. The last exceptional curve is a section, so $m_N=1$. By \eqref{pre:multiplicities} and Proposition~\ref{na:ample-adjoint},
\begin{equation*}
 2-2\Bigl(2+\sum_j m_j\Bigr)+\sum_j m_j^2=(K_S+F)^2>0.
\end{equation*}
Hence $m_1\geq3$, and intersection with the fiber through $p_1$ gives $m_1\leq k$. For $h<N$, the strict transform of the exceptional curve over $p_h$ is vertical, so $m_h$ is the sum of the multiplicities at the later centers on this curve. The first is $p_{h+1}$, and $m_h-m_{h+1}$ is therefore the sum over the remaining centers, all of index $j\geq h+2$. Each such $p_j$ lies on the exceptional curve over $p_{j-1}$ and, since the exceptional curves have simple normal crossings, on at most one earlier exceptional curve. Thus each center contributes to at most one of these differences. Summing over $i\leq h<N$ and using $m_N=1$, we obtain
\begin{equation*}
 m_i-1=\sum_{h=i}^{N-1}(m_h-m_{h+1})\leq\sum_{j=i+2}^{N}m_j.
\end{equation*}
Adding $m_{i+1}$ gives
\begin{equation}\label{eq:sum}
 \sum_{j>i}m_j\geq m_i+m_{i+1}-1.
\end{equation}
In particular, taking $i=1$ gives
\begin{equation}\label{eq:2m_1}
 \sum_jm_j\geq2m_1+m_2-1\geq2m_1.
\end{equation}
For each $i=1,\ldots,N-1$, multiplying both sides of \eqref{eq:sum} by $m_i-m_{i+1}\geq0$ gives
\begin{equation*}
 (m_i-m_{i+1})\sum_{j=i+1}^{N}m_j
 \geq(m_i-m_{i+1})(m_i+m_{i+1}-1).
\end{equation*}
Summing over $i=1,\ldots,N-1$, we obtain
\begin{equation*}
 \sum_{i=1}^{N-1}(m_i-m_{i+1})\sum_{j=i+1}^{N}m_j
 \geq\sum_{i=1}^{N-1}(m_i-m_{i+1})(m_i+m_{i+1}-1).
\end{equation*}
On the left, $m_j$ occurs in the inner sum precisely for $i=1,\ldots,j-1$. Collecting the terms with the same index $j$ gives
\begin{equation*}
\sum_{i=1}^{N-1}(m_i-m_{i+1})\sum_{j=i+1}^{N}m_j = \sum_{i=1}^{N-1}\sum_{j=i+1}^{N}(m_i-m_{i+1})m_j = \sum_{j=2}^{N}m_j\sum_{i=1}^{j-1}(m_i-m_{i+1}) = \sum_{j=2}^{N}m_j(m_1-m_j).
\end{equation*}

On the right, expanding each summand gives
\begin{equation*}
\begin{aligned}
 \sum_{i=1}^{N-1}(m_i-m_{i+1})(m_i+m_{i+1}-1)
 &=\sum_{i=1}^{N-1}\bigl(m_i(m_i-1)-m_{i+1}(m_{i+1}-1)\bigr)\\
 &=m_1(m_1-1).
\end{aligned}
\end{equation*}
Since the term with $j=1$ is zero, it follows that
\begin{equation}\label{eq:m1(m1-1)}
 \sum_{j=1}^{N}m_j(m_1-m_j)\geq m_1(m_1-1).
\end{equation}
As $m_1\leq k$, applying \eqref{eq:2m_1} and \eqref{eq:m1(m1-1)} to the two terms below gives
\begin{equation}\label{eq:m1(2k-m1-1)}
\begin{aligned}
 \sum_jm_j(k-m_j)
 &=(k-m_1)\sum_jm_j+\sum_jm_j(m_1-m_j)\\
 &\geq2m_1(k-m_1)+m_1(m_1-1)=m_1(2k-m_1-1).
\end{aligned}
\end{equation}

Let $\pi:S\to Y=\mathbb F_e$ contract the $A_i$, and put $q_i=\pi(A_i)$. Since $F\cdot B=k$ and $F\cdot A_i=c_i$, we may write $F\equiv ks+bf-\sum_i c_iA_i$. Using $-K_S\equiv2s+(e+2)f-\sum_i A_i$, we obtain
\begin{equation*}
 F^2=2kb-ek^2-\sum_i c_i^2,\qquad -K_S\cdot F=2b+(2-e)k-\sum_i c_i.
\end{equation*}
Together with \eqref{pre:multiplicities}, these identities give
\begin{equation}\label{eq:equality}
 \sum_jm_j(k-m_j)=k(-K_S\cdot F-2)-F^2
 =2k(k-1)-\sum_{i=1}^{6}c_i(k-c_i).
\end{equation}
As $F$ is ample, its intersections $c_i$ and $k-c_i$ with the two components of each reducible fiber are positive integers. Hence
\begin{equation}\label{eq:k-1}
 c_i(k-c_i)-(k-1)=(c_i-1)(k-c_i-1)\geq0.
\end{equation}
Summing \eqref{eq:k-1} over the six reducible fibers and using \eqref{eq:equality} and \eqref{eq:m1(2k-m1-1)}, we obtain
\begin{equation}\label{eq:upper}
 m_1(2k-m_1-1)\leq\sum_jm_j(k-m_j)
 \leq2k(k-1)-6(k-1)=2(k-1)(k-3).
\end{equation}
For $k=3,4,5$, the left-hand side is at least $6,12,18$, respectively, whereas the upper bound is $0,6,16$. Thus $k=6$. By \eqref{pre:multiplicities} and Proposition~\ref{na:ample-adjoint},
\begin{equation*}
 0<(K_S+F)^2=F^2-2\sum_jm_j-2=\sum_jm_j^2-2\sum_jm_j-2.
\end{equation*}

If $m_1=3$, then $(K_S+F)^2>0$ and \eqref{eq:m1(m1-1)} give
\begin{equation*}
 2\sum_jm_j+2<F^2\leq3\sum_jm_j-6.
\end{equation*}

Comparing the two bounds gives $\sum_jm_j\geq9$, and hence
\begin{equation*}
 \sum_jm_j(6-m_j)=6\sum_jm_j-F^2
 \geq3\sum_jm_j+6\geq33.
\end{equation*}
This contradicts the upper bound $30$ in \eqref{eq:upper}. Thus $m_1\geq4$, and \eqref{eq:upper} now gives
\begin{equation*}
 28\leq\sum_jm_j(6-m_j)\leq30.
\end{equation*}
By \eqref{eq:equality},
\begin{equation*}
 30-\sum_jm_j(6-m_j)
 =\sum_{i=1}^{6}c_i(6-c_i)-30
 =\sum_{i=1}^{6}\bigl(c_i(6-c_i)-5\bigr).
\end{equation*}
Since $1\leq c_i\leq6-c_i$, each summand on the right is $0$, $3$, or $4$. Their sum is at most $2$, so all vanish. Hence $c_i=1$ for every $i$, and
\begin{equation*}
 \sum_jm_j(6-m_j)=30.
\end{equation*}

Let $r$ be the largest index with $m_r>1$. All later multiplicities are one, and those at centers on the exceptional curve over $p_r$ sum to $m_r$. Hence $N-r\geq m_r\geq2$. The positive summands in the last equation are $5$, $8$, or $9$, and at least two are $5$. Removing two fives leaves $20$. A summand of $8$ or $9$ would then leave ~$12$ or $11$, respectively. Neither is possible, since one summand is at most $9$, two sum to $10$ or at least ~$13$, and three or more sum to at least $15$. Thus there are exactly six positive summands, all equal to ~$5$. They correspond to multiplicities $1$ or $5$, and any preceding multiplicities are $6$. If $m_j=5$ for some ~$j$, then $m_r=5$. Since $N-r\geq m_r$, at least five multiplicities equal to one follow $m_r$. Thus the sequence ends in either
\begin{equation*}
 (1,1,1,1,1,1) \qquad \text{or} \qquad (5,1,1,1,1,1).
\end{equation*}

Since $F\cdot A_i=1<m_1$, the $A_i$ avoid $p_1$, and the $q_i$ are simple base points of the image pencil on $Y$. If ~$m_1=5$, then $F^2=5^2+5=30$, so $\pi(F)^2=36$ and
\begin{equation*}
 \pi(F)\sim6s+(3+3e)f.
\end{equation*}
For $e=0$, the fiber of the opposite ruling through $\pi(p_1)$ would meet $\pi(F)$ in degree three at a point of multiplicity five. For $e=1$, we would have $\pi(F)\cdot s=0$, although $F$ meets the strict transform of $s$ positively. Therefore, $m_1=6$, and the fiber $L\in\vert B\vert$ through $p_1$ is smooth, since the components of a reducible fiber meet $F$ in degrees one and five. Since $F\cdot L=6$, the entire intersection is supported at $p_1$.
Over $\pi(L)$, perform an elementary transformation at each successive center of multiplicity six or five, as shown below for the first center.
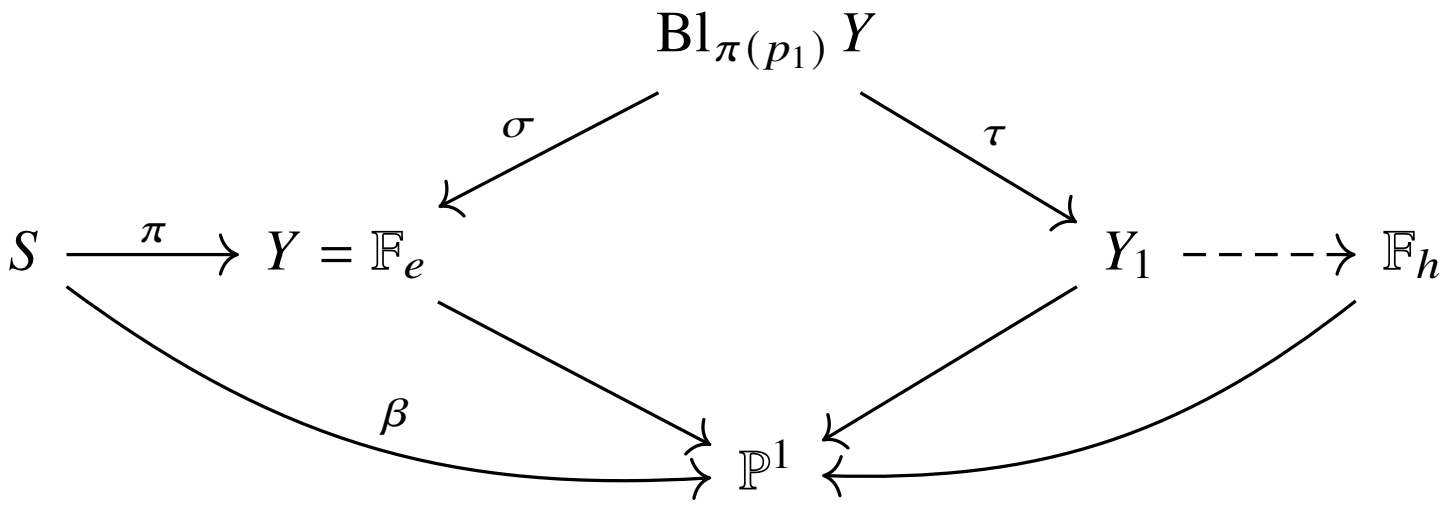
\begin{equation*}
\begin{tikzcd}[column sep=3em, row sep=2em, labels={inner sep=2pt}]
  & & \operatorname{Bl}_{\pi(p_1)}Y
      \arrow[dl,"\sigma"'] \arrow[dr,"\tau"]
  & & \\
  S \arrow[r,"\pi"] \arrow[drr, bend right=20, "\beta"]
  & Y=\mathbb{F}_e \arrow[dr]
  & & Y_1 \arrow[r,dashed] \arrow[dl]
  & \mathbb{F}_h \arrow[dll, bend left=20] \\
  & & \mathbb{P}^1 & &
\end{tikzcd}
\end{equation*}

Here $\tau$ contracts the strict transform of $\pi(L)$, and the dashed arrow denotes the remaining elementary transformations, if any. An elementary transformation at a point of multiplicity $n$ changes the self-intersection of the general member by $(6-n)^2-n^2$. Indeed, after the blow-up, the general member meets the fiber to be contracted in degree $6-n$. When $n=6$, it is disjoint from this fiber, so the remaining base points on the general member are unaffected. Let $G$ be the transform of $F$ on $\mathbb F_h$. Starting from $\pi(F)^2=6+\sum_jm_j^2$, the initial sixes contribute zero after transformation, and the last six multiplicities contribute one each. Thus $G^2=12$. Writing $G\sim6s+bf$, we obtain
\begin{equation*}
 12=12b-36h,\qquad G\cdot s=b-6h\geq0.
\end{equation*}
Hence $b=1+3h$ and $1-3h\geq0$, so $h=0$ and $G\sim6s+f$. Let $L_0$ be the fiber on $\mathbb F_0$ over $\beta(p_1)$. Since ~$F$ has a single branch at $p_1$ and meets $L$ nowhere else, its normalization has only one point over $\beta(p_1)$. The transformations preserve the ruling, so $G$ meets $L_0$ at a single point. Away from $L_0$, two general members meet only at $q_1,\ldots,q_6$, transversely at each point. As $G^2=12$, their remaining intersection is supported on $L_0$. They therefore meet $L_0$ at the same point, denoted by $q_0$. Let $Q_0$ and $\Gamma_{i,0}$ be the fibers of the opposite ruling through $q_0$ and $q_i$, respectively. These seven fibers are distinct, since $G$ meets each in degree one. Since $G\cdot L_0=6$, the pencil cuts out $6q_0$ on $L_0$ and $q_0$ on $Q_0$. Hence each fiber is contained in a unique pencil member. Denote the member containing $L_0$ by $G_\infty$. Its residual divisor has class $6s$ and passes through $q_1,\ldots,q_6$, so
\begin{equation*}
 G_\infty=L_0+\sum_{i=1}^6\Gamma_{i,0}.
\end{equation*}

In particular, $G_\infty$ does not contain $Q_0$. Write the member containing $Q_0$ as
\begin{equation*}
 G_0=C_0+(6-d)Q_0,\qquad C_0\sim ds+f,
\end{equation*}
where $C_0$ does not contain $Q_0$. A reducible member of class $6s+f$ contains a fiber of the opposite ruling. Since each member other than $G_\infty$ meets $L_0$ only at $q_0$, the only such fiber it can contain is $Q_0$. Removing $Q_0$ from $G_0$ with its full multiplicity therefore leaves an irreducible curve $C_0$, and all members other than $G_0$ and $G_\infty$ are irreducible. Moreover, since $C_0$ passes through $q_1,\ldots,q_6$ on distinct fibers of the original ruling, it cannot itself be a fiber. Hence $d\geq1$, while $6-d\geq1$ gives $d\leq5$.

Let $C$, $C'$, and $\Gamma_i$ be the strict transforms on $S$ of $C_0$, $Q_0$, and $\Gamma_{i,0}$, respectively, and denote by $F_0$ and $F_\infty$ the pencil members on $S$ corresponding to $G_0$ and $G_\infty$. We claim that only $F_0$ and $F_\infty$ can contain ~$L$. Indeed, if the generic point of $L$ does not map to $q_0$, only $F_\infty$ can contain $L$, since only $G_\infty$ meets $L_0$ away from $q_0$. Now suppose that $L$ maps to $q_0$. Its multiplicity in the pullback of $G_\infty$ is one, since $L_0$ is a ruling fiber and none of the $\Gamma_{i,0}$ passes through $q_0$. Its multiplicity in the pullback of $G_0$ is at least two, since both $C_0$ and $Q_0$ pass through $q_0$. Thus any linear combination with nonzero $G_\infty$ term has multiplicity one along $L$. After subtracting the fixed component $L$, only $F_0$ contains $L$ in this case. Since the $A_i$ are sections of the resolved pencil, all members other than $F_0$ and $F_\infty$ remain irreducible on $S$.

Next, note that each component of the polar boundary is vertical for the pencil. By Lemma~\ref{na:shrinking}, we may include a general member in the boundary. Each boundary component outside $F_0\cup F_\infty$ is an irreducible member of the pencil and may therefore be replaced by $F_\infty$ with the same coefficient. This yields an effective representative of $H_a$ supported on $C,C',L,\Gamma_1,\ldots,\Gamma_6$, with each $\Gamma_i$ receiving a positive coefficient from the replacement of the general member. For each $i$, only $C$ and $\Gamma_i$ meet $A_i$, both with intersection number one. It follows from $H_a\cdot A_i=1$ that the $\Gamma_i$ have a common coefficient $\delta>0$ and that $C$ has coefficient $1-\delta$. Intersecting with $B$ then gives the coefficient of $C'$ as
\begin{equation*}
 2-d(1-\delta)-6\delta=2-d-(6-d)\delta.
\end{equation*}
Since $1\leq d\leq5$ and $\delta>0$, this coefficient is nonnegative only if $d=1$. Thus $C$ and $C'$ are sections of ~$\beta$, with coefficients $1-\delta$ and $1-5\delta$, respectively.

Now write $\pi(C)\sim s+cf$ and $\pi(C')\sim s+qf$ on $Y$. Since the section $\pi(C)$ passes through $q_1,\ldots,q_6$, we have
\begin{equation*}
 C^2=2c-e-6\geq-1,
\end{equation*}
and in particular $c\geq3$. The birational map from $Y$ to $\mathbb F_0$ is an isomorphism away from $\pi(L)$ and $L_0$. At most one of the fibers $\Gamma_{i,0}$ contains the image of the generic point of $\pi(L)$. For each of the remaining indices, take a general ruling fiber in the relation $C_0\sim\Gamma_{i,0}+f$. Pulling back to a common resolution and pushing forward to $Y$ gives
\begin{equation*}
 \pi(C)+r\pi(L)\sim\pi(\Gamma_i)+f
\end{equation*}
for some $r\geq0$, since only the pullback of $C_0$ can contribute a component mapping onto $\pi(L)$. As $\pi(C)\sim s+cf$ and $\pi(L)\sim f$, the coefficient of $f$ in $\pi(\Gamma_i)$ is $c+r-1\geq c-1$ for at least five indices. Comparing coefficients of $f$ in the pushforward of the polar divisor therefore gives
\begin{equation*}
\begin{aligned}
 e+2+a\geq (1-\delta)c+(1-5\delta)q+5\delta(c-1)=c+(1-5\delta)q+\delta(4c-5)>c,
\end{aligned}
\end{equation*}
where the strict inequality follows from $q\geq0$, $1-5\delta\geq0$, and $c\geq3$. As $e\in\{0,1\}$ and $a\leq1$, this forces $e=1$ and $c=3$. Moreover, if $q\geq1$, the same inequality gives $3+a\geq4+2\delta$, contrary to $a\leq1$. Hence $\pi(C)\sim s+3f$ and $\pi(C')\sim s$ on $\mathbb F_1$. Finally, recall that $\pi(C)$ passes through all six $q_i$, whereas $\pi(C')$ avoids them. Therefore,
\begin{equation*}
 C^2=(s+3f)^2-6=-1,\qquad (C')^2=s^2=-1,\qquad C\cdot C'=(s+3f)\cdot s=2.
\end{equation*}
Since $C_0$ and $Q_0$ meet only at $q_0\in L_0$, the sections $C$ and $C'$ are disjoint away from $L$. As $C$ meets $L$ at a single point, the two $(-1)$-sections meet there with intersection multiplicity two and form the required tacnodal pair for $\beta$.
\end{proof}

In the tacnodal case, the construction in Proposition~\ref{ap:construction} also gives a cylinder realizing Proposition~\ref{ap:low-degree} whose pencil satisfies the six-section condition.

\begin{remark}
Suppose that $0<a\leq1$ and that $\beta$ admits no tacnodal pair. Then the pencil induced by any $H_a$-polar cylinder has an ample general member $F$ satisfying $B\cdot F\geq7$ by Theorem~\ref{na:characterization} and Proposition~\ref{ap:low-degree}. Its adjoint $K_S+F$ is nef and big by Proposition~\ref{na:ample-adjoint}. Whether such a cylinder exists remains open, even under the six-section condition.
\end{remark}

\section*{Statements and Declarations}

\noindent\textbf{Funding.} The first author was supported by the Institute for Basic Science (IBS-R032-D1). The second author was supported by National Research Foundation of Korea grants from the Korean government (MSIT, RS-2024-00341743) and Ministry of Education (Basic Science Research Program, RS-2025-25415913). The third author was supported by the Russian Science Foundation (grant no.~25-21-00277).

\smallskip
\noindent\textbf{Competing interests.} The authors declare that they have no competing interests.

\smallskip
\noindent\textbf{Data availability.} No datasets were generated or analysed in this study.

\smallskip
\noindent\textbf{AI disclosure.}
The authors used generative AI to assist with the construction in Example~\ref{ap:counterexample}. They take full responsibility for the content of this article.

\bibliographystyle{siam}
\bibliography{Ref}
\end{document}